\documentclass[conference]{IEEEtran}
\IEEEoverridecommandlockouts

\usepackage{cite}
\usepackage{amsmath,amssymb,amsfonts}
\usepackage{algorithmic}
\usepackage{graphicx}
\usepackage{textcomp}
\usepackage{xcolor}
\def\BibTeX{{\rm B\kern-.05em{\sc i\kern-.025em b}\kern-.08em
    T\kern-.1667em\lower.7ex\hbox{E}\kern-.125emX}}

\usepackage[english]{babel}
\usepackage{amsmath,amssymb,amsthm,mathrsfs,stmaryrd,upgreek}
\usepackage{float}
\usepackage{placeins}
\usepackage{graphicx}
\usepackage{tikz}
\usepackage{tikz-cd}
\usepackage{float}
\usepackage{hyperref}
\usepackage{enumerate}
\usepackage{verbatim}
\usepackage[commandnameprefix=always]{changes} 
\usepackage{xcolor}
\usepackage{float}
\usepackage{geometry}  
\usepackage{setspace} 
\usepackage{comment}
\theoremstyle{definition}
\newtheorem{Thm}{Theorem}[section]

\newtheorem{Cor}[Thm]{Corollary}

\numberwithin{equation}{section}

\addto\captionsitalian{}

\newcommand{\join}{\vee}
\newcommand{\meet}{\wedge}

\newcommand{\alg}[1]{{\textbf{\upshape #1}}}
\newcommand{\vv}[1]{\mathcal {#1}}

\renewcommand{\a}{\alpha}
\renewcommand{\b}{\beta}
\renewcommand{\d}{\delta}
\newcommand{\f}{\varphi}
\newcommand{\g}{\gamma}
\newcommand{\e}{\varepsilon}
\renewcommand{\th}{\theta}
\renewcommand{\o}{\omega}

\newcommand{\Con}{\operatorname{\mathbf{Con}}}
\newcommand{\con}{\operatorname{Con}}
\newcommand{\adm}{\operatorname{\mathbf{Adm}}}

\begin{document}

\title{On Some Applications of Freese's Technique 
%
}

\author{
\IEEEauthorblockN{Stefano Fioravanti}
\IEEEauthorblockA{\textit{Charles University}\\
Prague, Czech Republic \\
stefano.fioravanti66@gmail.com}
\and
\IEEEauthorblockN{Claudia Fracchia}
\IEEEauthorblockA{\textit{University of Siena}\\
Siena, Italy \\
c.fracchia@student.unisi.it}
\and
\IEEEauthorblockN{Ludovica Lisi}
\IEEEauthorblockA{\textit{University of Siena}\\
Siena, Italy \\
l.lisi4@student.unisi.it}
}

\maketitle

\begin{abstract}
This paper investigates Freese's technique, a classical method for studying congruence varieties. We apply it to finite subdirectly irreducible lattices associated with varieties covering the smallest non-modular variety and with non-meet-semidistributive varieties. We describe explicitly the lattices arising from the construction and examine when these constructions are uniquely determined. Our aim is to deepen understanding of a technique that has played a crucial role in establishing numerous results on congruence varieties.
\end{abstract}


\section{Introduction}

Our motivation comes from a result of R. Freese and P. Lipparini \cite{Freese2024}, whose proof uses the congruence sublattice of an algebra to identify specific sublattices of congruence lattices of a subpower of the algebra. This approach, later termed \emph{Freese's technique} in \cite{ABF}, provides a tool for studying lattice omission in congruence varieties. This line of research has a long history, dating back to the characterizations of modular and distributive lattices \cite{Dedekind1900, Birkhoff1935OnTS}, and includes subsequent work on congruence lattice omissions \cite{Jnsson1968, Freese1995}. As observed by Nation \cite{Nation1974}, however, congruence lattices and lattices are fundamentally different, since some varieties of lattices are not congruence varieties.

More recently, Freese and collaborators \cite{Freese2024} studied lattice omission in varieties satisfying non-trivial congruence identities, while computer-based approaches, particularly neural networks, have been explored to uncover connections between lattice identities and lattice omission \cite{Ai4ua2, ai4ua1}. Building on \cite{ABF, Fioravanti2026, Freese1995, Freese2024}, we apply Freese's technique to several well-known lattices characterizing varieties covering the smallest non-modular variety, i.e., the variety generated by $\alg N_5$, \cite{JonssonRival1977}. The aim of this paper is to deepen our understanding of Freese's technique and its applications to the study of congruence varieties. This approach has proved fruitful in \cite{Jnsson1968, Freese2024} and numerous other works.

Applications of Freese's Technique to $\mathbf{N}_5$, $\mathbf{M}_3$, $\mathbf{D}_1$, and $\mathbf{D}_2$ are already known, see \cite{ABF, Fioravanti2026}.

We apply Freese's Technique to several lattices generating varieties that cover the variety generated by $\mathbf{N}_5$, namely  $\mathbf{L}_6$, $\mathbf{L}_7$, $\mathbf{L}_9$, and $\mathbf{L}_{15}$. We also consider the lattices $\mathbf{E}_1$ and $\mathbf{E}_2$, which characterize congruence meet-semidistributive varieties.


\subsection{Organization of the paper}

In Section \ref{Sec2}, we introduce the concepts and notation required throughout the paper. Section \ref{Sec3} presents Freese's Technique and explains its underlying mechanism. In Section \ref{Sec4}, we apply Freese's Technique to several new lattices. Finally, Section \ref{sec:conc} contains concluding remarks and possible directions for future work.

\section{Preliminaries and notation}
\label{Sec2}
In this section, we review the fundamental concepts of lattice theory required throughout the paper. For the basic notions and results of universal algebra, the reader is referred to \cite{BurrisSanka}.
Now consider a variety $\mathcal{V}$. Then we define: 
	$$\adm(\vv V) =\{\alg L \mid \alg L \leq \con(\alg A),  \alg A \in \vv  V\},$$
and we say that $\vv V$ \emph{admits} $\alg L$ if $\alg L \in \adm(\vv V)$ while otherwise we say that $\vv V$ \emph{omits} $\alg L$.  The \emph{congruence variety} of $\vv V$ is the variety generated by $\adm(\vv V)$ and it is denoted by $\Con(\vv V)$. A variety of lattices is a congruence variety if it is equal to $\Con(\vv V)$ for some variety $\vv V$. In general $\adm(\vv V) \subsetneq \Con(\vv V)$.
Furthermore, we introduce the concept of \emph{filter of omission} or \emph{omission class}. Let $\Gamma$ be a class of lattices. Then:
	$$
	\mathfrak F(\Gamma)=\{\vv V: \alg L \notin \adm(\vv V), \text{for all}\ \alg L \in \Gamma\}
	$$
	and we refer to $\mathfrak F(\Gamma)$ as the \emph{omission class of $\Gamma$}.

\section{Freese's  Technique}   
\label{Sec3}
Let $\alg A$ be an algebra and $\alpha\in\Con(\alg A)$. We denote by $\alg A^n(\alpha)$ the subalgebra of $\alg A^n$ with universe
\begin{align*}
A^n(\alpha):=&\{(a_1,\ldots,a_n)\in A^n\mid
(a_i,a_j)\in\alpha \,\\& \forall i,j\le n\}.
\end{align*}

Given a lattice $\alg L$, a variety $\vv V$, and $\alg A\in\vv V$, we ask which properties of $\Con(\alg A)$ determine whether $\alg L\in\Con(\vv V)$. Freese proposed investigating whether there exist $\alpha\in\Con(\alg A)$ and $n\geq 1$ such that
\[
\alg L\leq\Con(\alg A^n(\alpha)).
\]
This approach is known as \emph{Freese's technique}. We focus on $n=2$ and thus refer to it as the \emph{duplication technique}. The algebra $\alg A(\alpha)$ is a subdirect product of $\alg A^2$. For $\theta\in\Con(\alg A)$, define
\[
\theta_i:=\{((a_0,a_1),(b_0,b_1))\in A(\alpha)^2
\mid (a_i,b_i)\in\theta\}
\]
for $i \in \{0,1\}$ and let $\eta_0,\eta_1$ be the kernels of the two coordinate projections of $\alg A(\alpha)$. By the Homomorphism Theorem \cite{BurrisSanka},
\[
\Con(\alg A(\alpha))/\eta_0
\cong \Con(\alg A(\alpha))/\eta_1
\cong \Con(\alg A).
\]
Moreover, for $\gamma,\theta\in\Con(\alg A)$, the following identities hold in $\Con(\alg A(\gamma))$:
\begin{enumerate}
    \item If $\gamma\leq\theta$, then $\theta_0=\theta_1$.
    \item $\theta_i=\eta_i\vee(\theta_0\wedge\theta_1)$, for $i\in\{0,1\}$.
    \item $\gamma_0=\eta_0\vee\eta_1$.
\end{enumerate}

    \section{Applications of  Freese's technique}
    \label{Sec4}
    
    It is now well known that the varieties of lattices themselves form a lattice whose unique atom is the variety of distributive lattices. This atom is covered by the varieties generated by $\alg M_3$ and $\alg N_5$, which in turn have their own covers. The variety generated by $\alg M_3$ has exactly three covers, whereas Ralph McKenzie proved the existence of fifteen subdirectly irreducible lattices $\textbf{L}_1,\textbf{L}_2,\ldots,\textbf{L}_{15}$ generating the varieties that cover the variety generated by $N_5$ \cite{JonssonRival1977}. Subsequently, Bjarni Jónsson and Ivan Rival proved that, besides these varieties and the variety generated by $\alg M_3\join \alg N_5$, there are no other varieties covering the variety generated by $\alg N_5$ \cite{JonssonRival1977}. In a different direction, Keith A. Kearnes and Emil W. Kiss proved that a lattice variety is meet-semidistributive if and only if it omits $\textbf{M}_3$, $\textbf{D}_1$, $\textbf{D}_2$, $\textbf{E}_1$, $\textbf{E}_2$, and $\textbf{G}$. In this paper, we apply Freese's Technique to several of these subdirectly irreducible lattices of particular interest:  $\textbf{L}_6$ (Figure~\ref{L6}), $\textbf{L}_7$ (Figure~\ref{L7}), $\textbf{L}_9$ (Figure~\ref{L9}), $\textbf{L}_{15}$ (Figure~\ref{L15}), $\textbf{E}_1$ (Figure~\ref{E1}), and $\textbf{E}_2$ (Figure~\ref{E2}).
\begin{figure}[H]
\centering
\begin{minipage}[b]{0.48\columnwidth}
\centering
\begin{tikzpicture}[scale=0.85, transform shape,nodes={font=\small}]
\draw (1,0)--(1.6,0.58)--(1.6,1.43)--(1,2)--(0,1)--(1,0);
\draw (0.5,1)--(1.3,1.72);
\draw (0.5,1)--(1.3,0.29);

\draw[fill] (1,0)circle[radius=0.03];
\draw[fill] (1.6,0.58)circle[radius=0.03];
\draw[fill] (1.6,1.43)circle[radius=0.03];
\draw[fill] (1,2)circle[radius=0.03];
\draw[fill] (0,1)circle[radius=0.03];
\draw[fill] (1.3,1.72)circle[radius=0.03];
\draw[fill] (1.3,0.29)circle[radius=0.03];
\draw[fill] (0.5,1)circle[radius=0.03];

\node[below] at (1,-0.1){$0$};
\node[right] at (1.7,0.58){$\d$};
\node[right] at (1.7,1.43){$\mu$};
\node[left] at (-0.1,1){$\b$};
\node[right] at (0.52,0.9){$\g$};
\node[right] at (1.3,1.79){$\f$};
\node[right] at (1.3,0.27){$\a$};
\node[above] at (1,2.1){$\o$};
\end{tikzpicture}
\caption{$\alg{L}_6$}
\label{L6}
\end{minipage}
\hfill
\begin{minipage}[b]{0.48\columnwidth}
\centering
\begin{tikzpicture}[scale=0.45, transform shape, nodes={font=\Large}]
\draw (2,0)--(0,2)--(2,4)--(4,2)--(2,0);
\draw (2.75,3.25)--(0.75,1.25);
\draw (1.25,3.25)--(2,2.5);

\draw[fill] (0,2)circle[radius=0.06];
\draw[fill] (2,0)circle[radius=0.06];
\draw[fill] (4,2)circle[radius=0.06];
\draw[fill] (2,4)circle[radius=0.06];
\draw[fill] (0.75,1.25)circle[radius=0.06];
\draw[fill] (2.75,3.25)circle[radius=0.06];
\draw[fill] (1.25,3.25)circle[radius=0.06];
\draw[fill] (2,2.5)circle[radius=0.06];
\draw[fill] (1.375,1.875)circle[radius=0.06];

\node[below] at (2,-0.1){$0$};
\node[right] at (4.1,2){$\b$};
\node[left] at (-0.1,2){$\g$};
\node[below left] at (0.75,1.25){$\a$};
\node[right] at (2.1,2.5){$\e$};
\node[left] at (1.15,3.35){$\rho$};
\node[above right] at (2.75,3.25){$\mu$};
\node[left] at (1.3,1.9){$\d$};
\node[above] at (2,4.1){$\o$};
\end{tikzpicture}
\caption{$\alg{L}_7$}
\label{L7}
\end{minipage}
\end{figure}

\begin{figure}[H]
\centering
\begin{minipage}[b]{0.48\columnwidth}
\centering
\begin{tikzpicture}[scale=0.50, transform shape, nodes={font=\Large}]
\draw (2,0)--(0,2)--(2,4)--(4,2)--(2,0);
\draw (1.5,0.5)--(3.5,2.5);
\draw (1.5,3.5)--(3,2);

\draw[fill] (0,2)circle[radius=0.06];
\draw[fill] (2,0)circle[radius=0.06];
\draw[fill] (4,2)circle[radius=0.06];
\draw[fill] (2,4)circle[radius=0.06];
\draw[fill] (1.5,0.5)circle[radius=0.06];
\draw[fill] (3.5,2.5)circle[radius=0.06];
\draw[fill] (3,2)circle[radius=0.06];
\draw[fill] (1.5,3.5)circle[radius=0.06];
\draw[fill] (0.75,1.25)circle[radius=0.06];

\node[below] at (2,-0.1){$0$};
\node[right] at (4.1,2){$\b$};
\node[right] at (3.6,2.6){$\g$};
\node[above] at (2,4.1){$\o$};
\node[left] at (1.4,3.6){$\sigma$};
\node[left] at (-0.1,2){$\f$};
\node[left] at (0.65,1.2){$\e$};
\node[below left] at (1.5,0.5){$\a$};
\node[below right] at (3,2.3){$\d$};
\end{tikzpicture}
\caption{$\alg{L}_9$}
\label{L9}
\end{minipage}
\hfill
\begin{minipage}[b]{0.48\columnwidth}
\centering
\begin{tikzpicture}[scale=0.50, transform shape, nodes={font=\Large}]
\draw (2,0)--(0,2)--(2,4)--(4,2)--(2,0);
\draw (2.5,0.5)--(2,1)--(1.5,0.5);
\draw (1.5,3.5)--(2,3)--(2.5,3.5);
\draw (2,3)--(2,1);

\draw[fill] (0,2)circle[radius=0.06];
\draw[fill] (2,0)circle[radius=0.06];
\draw[fill] (4,2)circle[radius=0.06];
\draw[fill] (2,4)circle[radius=0.06];
\draw[fill] (1.5,0.5)circle[radius=0.06];
\draw[fill] (2,1)circle[radius=0.06];
\draw[fill] (2.5,0.5)circle[radius=0.06];
\draw[fill] (2,3)circle[radius=0.06];
\draw[fill] (1.5,3.5)circle[radius=0.06];
\draw[fill] (2.5,3.5)circle[radius=0.06];

\node[below] at (2,-0.1){$0$};
\node[right] at (4.1,2){$\e$};
\node[below right] at (2.5,0.5){$\b$};
\node[above] at (2,4.1){$\o$};
\node[above left] at (1.5,3.3){$\xi$};
\node[left] at (-0.1,2){$\f$};
\node[below left] at (1.5,0.5){$\a$};
\node[above right] at (2.5,3.4){$\sigma$};
\node[right] at (2.1,3.1){$\d$};
\node[right] at (2.1,1.1){$\g$};
\end{tikzpicture}
\caption{$\alg{L}_{15}$}
\label{L15}
\end{minipage}
\end{figure}

\begin{figure}[H]
\centering
\begin{minipage}[b]{0.48\columnwidth}
\centering
\begin{tikzpicture}[scale=0.8, transform shape, nodes={font=\small}]
\draw (1,0)--(1.6,0.58)--(1.6,1.43)--(1,2)--(0,1)--(1,0);
\draw (1,0)--(1,0.58)--(1.6,1.43);

\draw[fill] (1,0)circle[radius=0.03];
\draw[fill] (1.6,0.58)circle[radius=0.03];
\draw[fill] (1.6,1.43)circle[radius=0.03];
\draw[fill] (1,2)circle[radius=0.03];
\draw[fill] (0,1)circle[radius=0.03];
\draw[fill] (1,0.58)circle[radius=0.03];

\node[below] at (1,-0.1){$0$};
\node[right] at (1.7,0.58){$\a$};
\node[left] at (0.9,0.65){$\d$};
\node[right] at (1.7,1.43){$\g$};
\node[left] at (-0.1,1){$\b$};
\node[above] at (1,2.1){$\o$};
\end{tikzpicture}
\caption{$\alg{E}_1$}
\label{E1}
\end{minipage}
\hfill
\begin{minipage}[b]{0.48\columnwidth}
\centering
\begin{tikzpicture}[scale=0.8, transform shape, nodes={font=\small}]
\draw (1,0)--(1.6,0.58)--(1.6,1.43)--(1,2)--(0,1)--(1,0);
\draw (1,2)--(1,1.43)--(1.6,0.58);

\draw[fill] (1,0)circle[radius=0.03];
\draw[fill] (1.6,0.58)circle[radius=0.03];
\draw[fill] (1.6,1.43)circle[radius=0.03];
\draw[fill] (1,2)circle[radius=0.03];
\draw[fill] (0,1)circle[radius=0.03];
\draw[fill] (1,1.43)circle[radius=0.03];

\node[below] at (1,-0.1){$0$};
\node[right] at (1.7,0.58){$\a$};
\node[left] at (0.9,1.43){$\d$};
\node[right] at (1.7,1.43){$\g$};
\node[left] at (-0.1,1){$\b$};
\node[above] at (1,2.1){$\o$};
\end{tikzpicture}
\caption{$\alg{E}_2$}
\label{E2}
\end{minipage}
\end{figure}

    We now apply \textit{Freese's Technique} to the lattice $\textbf{L}_6$ (Figure \ref{L6}) with respect to the atom $\a$. In this case, we observe that the resulting lattice is uniquely determined.

\begin{Thm}
\label{thm1}
Let \textbf{A} be an algebra such that $\textbf{L}_6 \le \con(\mathbf{A})$ (Figure \ref{L6}). Then $\con(\mathbf{A}(\a))$ contains a sublattice isomorphic to $\textbf{Z}_1$ (Figure \ref{Z1}).
\end{Thm}

\begin{figure}[H]
\centering
\begin{tikzpicture}[scale=0.80, every node/.style={transform shape}]
\draw (2,0)--(4,2);
\draw (4,2)--(4,4);
\draw (4,4)--(2,6);
\draw (2,6)--(0,4);
\draw (0,4)--(0,2);
\draw (0,2)--(2,0);
\draw (2,4)--(0,2);
\draw (2,4)--(4,2);
\draw (0,4)--(2,2);
\draw (4,4)--(2,2);
\draw (2,0)--(2,2);
\draw (2,4)--(2,6);
\draw (2,4)--(1.25,4.75);
\draw (1.25,4.75)--(2,5.5);

\draw[fill](2,0)circle[radius=0.05];
\draw[fill](4,2)circle[radius=0.05];
\draw[fill](4,4)circle[radius=0.05];
\draw[fill](2,6)circle[radius=0.05];
\draw[fill](0,4)circle[radius=0.05];
\draw[fill](0,2)circle[radius=0.05];
\draw[fill](2,4)circle[radius=0.05];
\draw[fill](2,2)circle[radius=0.05];
\draw[fill](1.25,4.75)circle[radius=0.05];
\draw[fill](2,5.5)circle[radius=0.05];
\draw[fill](2,4.5)circle[radius=0.05];
\draw[fill](2,5)circle[radius=0.05];

\node at (2,-0.3){$0$};
\node at (-0.3,4){$\b_0$};
\node at (2.7,2){$\b_0 \land \b_1$};
\node at (4.3,2){$\eta_1$};
\node at (4.3,4){$\b_1$};
\node at (2,6.2){$\o_0=\o_1$};
\node at (-0.3,2){$\eta_0$};
\node at (2.8,4){$\a_0 = \a_1$};
\node at (0.6,4.75){$\g_0 = \g_1$};
\node at (2.8,5.5){$\phi_0 = \phi_1$};
\node at (2.8,4.5){$\d_0 = \d_1$};
\node at (2.8,5){$\mu_0 = \mu_1$};
\end{tikzpicture}
\caption{$\textbf{Z}_1$}
\label{Z1}
\end{figure}

\begin{proof}
By Correspondence Theorem \cite{BurrisSanka}, we have that $\con(\mathbf{A}(\a))/\eta_0 \cong \con(\mathbf{A}(\a))/\eta_0 \cong \textbf{L}_6$. The relations among the congruences follow from Lemma 3.1 in \cite{ABF}. It remains to show that $\a_0 \join (\b_0 \meet \b_1) = \o_0$, but it follows easily by Lemma 3.1 in \cite{ABF}. It is not hard to see that in Figure \ref{Z1} none of the congruences appearing in it can collapse to another.
\end{proof}
    
 We now apply \textit{Freese's Technique} to the lattice $\textbf{L}_7$ (Figure \ref{L7}) with respect to the atom $\a$. In this case, we observe that the resulting lattice is again uniquely determined. The proof is omitted, as it is identical to that of $\textbf{Z}_{1}$.

\begin{Thm}
\label{thm2}
Let \textbf{A} be an algebra such that $\textbf{L}_7 \le \con(\mathbf{A})$ (Figure \ref{L7}). Then $\con(\mathbf{A}(\a))$ contains a sublattice isomorphic to $\textbf{Z}_2$ (Figure \ref{Z2}).
\end{Thm}

\begin{figure}[H]
\centering
\begin{tikzpicture}[scale=0.80, every node/.style={transform shape}]
\draw (2,0)--(4,2);
\draw (4,2)--(4,4);
\draw (4,4)--(2,6);
\draw (2,6)--(0,4);
\draw (0,4)--(0,2);
\draw (0,2)--(2,0);
\draw (2,6.7)--(2,4);
\draw (2,4)--(0,2);
\draw (2,4)--(4,2);
\draw (0,2)--(2,4);
\draw (2,4)--(4,2);
\draw (2,2)--(2,0);
\draw (0,4)--(2,2);
\draw (2,2)--(4,4);
\draw (2,4)--(0.6,5.3);
\draw (2,6.7)--(0.6,5.3);
\draw (2,5.3)--(1.3,6);

\draw[fill](2,0)circle[radius=0.05];
\draw[fill](4,2)circle[radius=0.05];
\draw[fill](4,4)circle[radius=0.05];
\draw[fill](2,6)circle[radius=0.05];
\draw[fill](0,4)circle[radius=0.05];
\draw[fill](0,2)circle[radius=0.05];
\draw[fill](2,4.7)circle[radius=0.05];
\draw[fill](2,5.3)circle[radius=0.05];
\draw[fill](2,2)circle[radius=0.05];
\draw[fill](2,4)circle[radius=0.05];
\draw[fill](2,6.7)circle[radius=0.05];
\draw[fill](0.6,5.3)circle[radius=0.05];
\draw[fill](1.3,6)circle[radius=0.05];

\node at (2,-0.3){$0$};
\node at (4.3,2){$\eta_1$};
\node at (4.3,4){$\b_1$};
\node at (-0.3,2){$\eta_0$};
\node at (-0.3,4){$\b_0$};
\node at (2.8,4){$\a_0 = \a_1$};
\node at (2.8,4.7){$\d_0=\d_1$};
\node at (2.8,5.3){$\e_0=\e_1$};
\node at (-0.1,5.3){$\g_0=\g_1$};
\node at (2.8,6){$\mu_0=\mu_1$};
\node at (0.6,6){$\rho_0=\rho_1$};
\node at (2.8,2){$\b_0 \land \b_1$};
\node at (2,6.9){$\o_0=\o_1$};
\end{tikzpicture}
\caption{$\textbf{Z}_2$}
\label{Z2}
\end{figure}

The proof of the previous theorem is similar to the one of Theorem \ref{thm1}.

    We now investigate the application of Freese's Technique to the lattice $\textbf{L}_9$ (Figure \ref{L9}) with respect to the atom $\a$.

\begin{Thm}
\label{thm3}
Let \textbf{A} be an algebra such that $\textbf{L}_9 \le \con(\mathbf{A})$ (Figure \ref{L9}). Then $\con(\alg A(\a))$ contains a sublattice isomorphic to $\textbf{Z}_3$ (Figure \ref{Z3}).
\end{Thm}

\begin{figure}[h]
\centering
\begin{tikzpicture}[scale=0.70, every node/.style={transform shape}]
\draw (2,0)--(4,2);
\draw (4,2)--(4,4);
\draw (4,4)--(2,6);
\draw (2,6)--(0,4);
\draw (0,4)--(0,2);
\draw (0,2)--(2,0);
\draw (2,6)--(2,4);
\draw (2,4)--(0,2);
\draw (2,4)--(4,2);
\draw (0,2)--(2,4);
\draw (2,4)--(4,2);
\draw (2,4)--(4,6);
\draw (4,6)--(4,8);
\draw (4,8)--(2,6);
\draw (2,2)--(2,0);
\draw (0,4)--(2,2);
\draw (2,2)--(4,4);
\draw (2,5)--(4,7);

\draw[fill](3.1,5.1)circle[radius=0.05];
\draw[fill](2,0)circle[radius=0.05];
\draw[fill](4,2)circle[radius=0.05];
\draw[fill](4,4)circle[radius=0.05];
\draw[fill](2,6)circle[radius=0.05];
\draw[fill](0,4)circle[radius=0.05];
\draw[fill](0,2)circle[radius=0.05];
\draw[fill](2,4)circle[radius=0.05];
\draw[fill](4,6)circle[radius=0.05];
\draw[fill](4,8)circle[radius=0.05];
\draw[fill](2,2)circle[radius=0.05];
\draw[fill](2,5)circle[radius=0.05];
\draw[fill](4,7)circle[radius=0.05];

\node at (4.8,7){$\sigma_0 = \sigma_1$};
\node at (3.8,5){$\e_0 = \e_1$};
\node at (2,-0.3){$0$};
\node at (4.3,2){$\eta_1$};
\node at (4.3,4){$\beta_1$};
\node at (-0.3,2){$\eta_0$};
\node at (-0.3,4){$\beta_0$};
\node at (1.2,4){$\a_0 = \a_1$};
\node at (1.2,5){$\d_0 = \d_1$};
\node at (1.2,6){$\g_0 = \g_1$};
\node at (4.8,6){$\varphi_o = \varphi_1$};
\node at (2.8,2){$\beta_0 \land \beta_1$};
\node at (4,8.25){$\o_0=\o_1$};
\end{tikzpicture}
\caption{$\textbf{Z}_3$}
\label{Z3}
\end{figure}

\begin{proof}
By the Correspondence Theorem \cite{BurrisSanka}, we have that $\con(\mathbf{A}(\a))/\eta_0 \cong \con(\mathbf{A}(\a))/\eta_1 \cong \textbf{L}_9$. The following joins are easily verified:
\begin{enumerate}
    \item $\a_0 \join (\b_0 \meet \b_1) = \g_0$:
   \item $\e_0 \join (\b_0 \meet \b_1) = \o_0$:
    \end{enumerate}
    The remaining joins and meets, and the fact that none of the congruences in the picture collapse, can be easily verified using  Lemma 3.1 in \cite{ABF}.
\end{proof}

    The preceding applications yield a uniquely determined lattice in each case. We now consider $\alg L_{15}$, for which the situation could be different. In this case, we observe a similar yet different behavior with respect to \cite[Theorem 1]{ABF}. The resulting lattice, which has a structure similar to \cite[Theorem 1]{ABF}, potentially generates a diamond through the congruence ($\beta_0\wedge\varepsilon_1$) and ($\varepsilon_0\wedge\beta_1$). This gives rise to two possible configurations in \cite[Theorem 1]{ABF}, but in this case, interestingly, the diamond always collapses to one congruence.

\begin{Thm}
\label{thm4}
Let \textbf{A} be an algebra such that $\textbf{L}_{15}\leq \con(\mathbf{A})$ (Figure \ref{L15}). Then $\con(\alg A(\a))$ contains a sublattice isomorphic to $\textbf{Z}_4^1$.
\end{Thm}

\vspace{-0.2cm}
\begin{figure}[H]
\centering


\begin{minipage}[t]{0.48\columnwidth}
\centering
\begin{tikzpicture}[scale=0.60, transform shape]

\draw (2,0)--(-0.1,1.75);
\draw (-0.1,1.75)--(2,3.4);
\draw (2,3.4)--(4.15,1.75);
\draw (-0.1,2.55)--(-0.1,1.75);
\draw (-0.1,2.55)--(-0.1,3.85);
\draw (-0.1,3.85)--(2,5.5);
\draw (2,6.15)--(2,3.4);
\draw (4.15,3.85)--(4.15,2.55);
\draw (4.15,2.55)--(4.15,2.75);
\draw (4.15,3.85)--(2,5.5);
\draw (2,0)--(2,2.25);
\draw (-0.1,1.75)--(2,0);
\draw (-0.1,2.55)--(2,0.875);
\draw (-0.1,3.85)--(2,2.25);
\draw (4.15,3.85)--(2,2.25);
\draw (4.15,2.55)--(2,0.875);
\draw (4.15,1.75)--(2,0);
\draw (4.15,1.75)--(4.15,2.55);
\draw (-0.1,2.55)--(2,4.2);
\draw (4.14,2.55)--(2,4.2);
\draw (0.3,4.8)--(2,3.4);
\draw (2,6.15)--(0.3,4.8);
\draw (2,4.8)--(1.2,5.5);

\draw[fill] (2,0)circle[radius=0.05];
\draw[fill] (2,0.875)circle[radius=0.05];
\draw[fill] (2,2.25)circle[radius=0.05];
\draw[fill] (-0.1,1.75)circle[radius=0.05];
\draw[fill] (-0.1,2.55)circle[radius=0.05];
\draw[fill] (-0.1,3.85)circle[radius=0.05];
\draw[fill] (2,3.4)circle[radius=0.05];
\draw[fill] (4.15,3.85)circle[radius=0.05];
\draw[fill] (4.15,2.55)circle[radius=0.05];
\draw[fill] (4.15,1.75)circle[radius=0.05];
\draw[fill] (2,5.5)circle[radius=0.05];
\draw[fill] (2,4.2)circle[radius=0.05];
\draw[fill] (2,4.8)circle[radius=0.05];
\draw[fill] (2,6.15)circle[radius=0.05];
\draw[fill] (0.3,4.8)circle[radius=0.05];
\draw[fill] (1.2,5.5)circle[radius=0.05];

\node at (2,-0.3){$0$};
\node at (-0.4,1.75){$\eta_0$};
\node at (-0.4,2.5){$\beta_0$};
\node at (-0.4,3.85){$\varepsilon_0$};
\node at (2.75,5.5){$\sigma_0=\sigma_1$};
\node at (4.45,3.85){$\varepsilon_1$};
\node at (4.45,2.5){$\beta_1$};
\node at (4.45,1.75){$\eta_1$};
\node at (2.75,3.5){$\alpha_0=\alpha_1$};
\node at (2.75,2.25){$\varepsilon_0\land\varepsilon_1$};
\node at (2.75,0.875){$\beta_0\land\beta_1$};
\node at (2.75,4.2){$\gamma_0=\gamma_1$};
\node at (2.75,4.8){$\delta_0=\delta_1$};
\node at (2,6.4){$\omega_0=\omega_1$};
\node at (-0.4,4.8){$\varphi_0=\varphi_1$};
\node at (0.6,5.5){$\xi_0=\xi_1$};

\end{tikzpicture}
\caption{$\mathbf{Z}_4^1$}
\label{Z41}
\end{minipage}
\hfill
\begin{minipage}[t]{0.48\columnwidth}
\centering
\begin{tikzpicture}[scale=0.60, transform shape]

\draw (2,0)--(-0.1,1.75);
\draw (-0.1,1.75)--(2,3.4);
\draw (2,3.4)--(4.15,1.75);
\draw (-0.1,2.55)--(-0.1,1.75);
\draw (-0.1,2.55)--(-0.1,3.85);
\draw (-0.1,3.85)--(2,5.5);
\draw (2,6.15)--(2,3.4);
\draw (4.15,3.85)--(4.15,2.55);
\draw (4.15,2.55)--(4.15,2.75);
\draw (4.15,3.85)--(2,5.5);
\draw (2,0)--(2,0.875);
\draw (-0.1,1.75)--(2,0);
\draw (-0.1,2.55)--(2,0.875);
\draw (-0.1,3.85)--(2,2.25);
\draw (4.15,3.85)--(2,2.25);
\draw (4.15,2.55)--(2,0.875);
\draw (4.15,1.75)--(2,0);
\draw (4.15,1.75)--(4.15,2.55);
\draw (1.4,1.35)--(2,1.75);
\draw (2.6,1.35)--(2,1.75);
\draw (2,1.75)--(2,2.25);
\draw (-0.1,2.55)--(2,4.2);
\draw (4.14,2.55)--(2,4.2);
\draw (0.3,4.8)--(2,3.4);
\draw (2,6.15)--(0.3,4.8);
\draw (2,4.8)--(1.2,5.5);

\draw[fill] (2,0)circle[radius=0.05];
\draw[fill] (2,0.875)circle[radius=0.05];
\draw[fill] (2,2.25)circle[radius=0.05];
\draw[fill] (-0.1,1.75)circle[radius=0.05];
\draw[fill] (-0.1,2.55)circle[radius=0.05];
\draw[fill] (-0.1,3.85)circle[radius=0.05];
\draw[fill] (2,3.4)circle[radius=0.05];
\draw[fill] (4.15,3.85)circle[radius=0.05];
\draw[fill] (4.15,2.55)circle[radius=0.05];
\draw[fill] (4.15,1.75)circle[radius=0.05];
\draw[fill] (2,5.5)circle[radius=0.05];
\draw[fill] (2,1.75)circle[radius=0.05];
\draw[fill] (1.4,1.35)circle[radius=0.05];
\draw[fill] (2.6,1.35)circle[radius=0.05];
\draw[fill] (2,4.2)circle[radius=0.05];
\draw[fill] (2,4.8)circle[radius=0.05];
\draw[fill] (2,6.15)circle[radius=0.05];
\draw[fill] (0.3,4.8)circle[radius=0.05];
\draw[fill] (1.2,5.5)circle[radius=0.05];

\node at (2,-0.3){$0$};
\node at (-0.4,1.75){$\eta_0$};
\node at (-0.4,2.5){$\beta_0$};
\node at (-0.4,3.85){$\varepsilon_0$};
\node at (2.75,5.5){$\sigma_0=\sigma_1$};
\node at (4.45,3.85){$\varepsilon_1$};
\node at (4.45,2.5){$\beta_1$};
\node at (4.45,1.75){$\eta_1$};
\node at (2.75,3.5){$\alpha_0=\alpha_1$};
\node at (2.75,2.25){$\varepsilon_0\land\varepsilon_1$};
\node at (2.75,0.875){$\beta_0\land\beta_1$};
\node at (2.3,1.75){$\theta$};
\node at (0.7,1.35){$\beta_0\land\varepsilon_1$};
\node at (3.35,1.37){$\varepsilon_0\land\beta_1$};
\node at (2.75,4.2){$\gamma_0=\gamma_1$};
\node at (2.75,4.8){$\delta_0=\delta_1$};
\node at (2,6.4){$\omega_0=\omega_1$};
\node at (-0.4,4.8){$\varphi_0=\varphi_1$};
\node at (0.6,5.5){$\xi_0=\xi_1$};

\end{tikzpicture}
\caption{$\mathbf{Z}_4^2$}
\label{Z42}
\end{minipage}

\end{figure}

\begin{proof} By the  Correspondence Theorem \cite{BurrisSanka}, we have $ \con(\mathbf{A}(\a))/\eta_0\cong \con(\mathbf{A}(\a))/\eta_1\cong \textbf{L}_{15}.$ The following inequalities also follow. 
\begin{itemize} 
\item $ \a_0\join(\b_0\meet\b_1)=\g_0. $ 
\\Indeed, $ \b_0=\eta_0\join(\b_0\meet\b_1) \leq \a_0\join(\b_0\meet\b_1), $ and $ \b_1=\eta_1\join(\b_0\meet\b_1) \leq \a_1\join(\b_0\meet\b_1) = \a_0\join(\b_0\meet\b_1). $ Taking the join of these inequalities yields $ \b_0\join\b_1 = \g_0 \leq \a_0\join(\b_0\meet\b_1), $ and hence equality follows. 
\item $ \f_0\join(\b_0\meet\b_1)=\xi_0. $ 
\\Since $ \g_0 = \a_0\join(\b_0\meet\b_1) \leq \f_0\join(\b_0\meet\b_1), $ and $ \f_0 \leq \f_0\join(\b_0\meet\b_1), $ taking the join gives $ \g_0\join\f_0 = \xi_0 \leq \f_0\join(\b_0\meet\b_1), $ and therefore equality holds since $\xi_0 \geq \f_0, \b_0\meet\b_1$. 
\item $ \b_0\join(\e_0\meet\e_1)=\e_0. $ 
\\Since $ \e_0 = \eta_0\join(\e_0\meet\e_1) \leq \b_0\join(\e_0\meet\e_1), $ the desired equality follows observing that $\e_0 \geq \b_0, \e_0\meet\e_1$. 
\item $ \a_0\join(\e_0\meet\e_1)=\sigma_0. $ 
\\Indeed, $ \e_0 = \eta_0\join(\e_0\meet\e_1) \leq \a_0\join(\e_0\meet\e_1), $ and $ \e_1 = \eta_1\join(\e_0\meet\e_1) \leq \a_1\join(\e_0\meet\e_1) = \a_0\join(\e_0\meet\e_1). $ Taking the join yields $ \e_0\join\e_1 = \sigma_0 \leq \a_0\join(\e_0\meet\e_1), $ and hence equality follows. 
\end{itemize} 
From these equalities, it follows that 
\begin{itemize} 
\item $\g_0\join(\e_0\meet\e_1)=\sigma_0$; 
\item $\d_0\join(\e_0\meet\e_1)=\sigma_0$; 
\item $\sigma_0\join(\e_0\meet\e_1)=\sigma_0$; 
\item $\varphi_0\join(\e_0\meet\e_1)=\o_0$. 
\end{itemize} 

Let us now consider $\b_0\meet\e_1$ and $\e_0\meet\b_1$. A similar proof to the one for \cite[Theorem 1]{ABF} would lead to a sublattice isomorphic to $\alg Z_4^2$ (Figure \ref{Z42}) in case $\b_0\meet\e_1$ and $\e_0\meet\b_1$ are not comparable. We prove that this case cannot occur. Indeed, we can observe that $\e_0 \wedge \b_1 \leq (\e \wedge (\b \vee \alpha))_0 = \b_0$. Thus, $\e_0 \wedge \b_1 = \b_0 \wedge \b_1$. A symmetric argument also implies that $\b_0 \wedge \e_1 = \b_0 \wedge \b_1$.

Thus, the diamond $\{\b_0 \wedge \b_1, \b_0 \wedge \e_1, \e_0 \wedge \b_1, \e_0 \wedge \e_1\}$ in Figure \ref{Z42} collapses into the interval $\{\b_0 \wedge \b_1, \e_0 \wedge \e_1\}$.

It is not hard to see that all the joins and meets in Figure \ref{Z41} are respected and that none of the congruences appearing in it can collapse to another.

\end{proof}

   We now apply Freese's technique to $\alg E_1$

    \begin{Thm}
    \label{thm5}
Let \textbf{A} be an algebra such that $\textbf{E}_1 \le \con(\mathbf{A})$ (Figure \ref{E1}). Then $\con(\mathbf{A}(\alpha))$ contains a sublattice isomorphic to $\textbf{Z}_5$ (Figure \ref{Z5}) if $\eta_0 \le (\beta_0 \meet \beta_1) \join (\delta_0 \meet \delta_1)$.
\end{Thm}

\begin{proof}
By the Correspondence Theorem \cite{BurrisSanka}, we have that $\con(\mathbf{A}(\alpha))/\eta_0 \cong \con(\mathbf{A}(\alpha))/\eta_1 \cong \textbf{E}_1$. We will show that the other meets and joins are well represented. In particular, we observe that all meets involving $\eta_0$ and $\eta_1$ collapse to $0$:
\begin{itemize}
    \item $\eta_0 \meet \beta_1 = \beta_0 \meet \eta_1 = (\eta_0 \meet \beta_1) \join (\beta_0 \meet \eta_1) = 0$:
    
    Indeed, we have $\beta_0 \meet \eta_1 \le \beta_0 \meet \delta_1 \le \beta_0 \meet \gamma_1 = \beta_0 \meet \gamma_0 = \eta_0$ and, obviously, $\beta_0 \meet \eta_1 \le \eta_1$. Taking the meet, we obtain $\beta_0 \meet \eta_1 \le \eta_0 \meet \eta_1 = 0$. Similarly, $\eta_0 \meet \beta_1 \le \eta_0 \meet \eta_1 = 0$.

    \item $\eta_0 \meet \delta_1 = \delta_0 \meet \eta_1 = (\eta_0 \meet \delta_1) \join (\delta_0 \meet \eta_1) = 0$:
    
    Clearly, $(\eta_0 \meet \delta_1) \join (\delta_0 \meet \eta_1) \le \eta_0 \join \eta_1 = \alpha_0 = \alpha_1$. Moreover, since $\eta_0 \meet \delta_1 \le \delta_0 \meet \delta_1$ and $\delta_0 \meet \eta_1 \le \delta_0 \meet \delta_1$, taking the join yields $(\eta_0 \meet \delta_1) \join (\delta_0 \meet \eta_1) \le \delta_0 \meet \delta_1$. Taking the meet with $\alpha_0$ (or $\alpha_1$), we get:
    \begin{align*}
    (\eta_0 \meet \delta_1) \join (\delta_0 \meet \eta_1) 
    &\le \delta_0 \meet \delta_1 \meet \alpha_0 = \eta_0 \meet \delta_1 \\
    &= \delta_0 \meet \delta_1 \meet \alpha_1 = \delta_0 \meet \eta_1.
\end{align*}
    Since $\eta_0 \meet \delta_1 \le \eta_0$, $\delta_0 \meet \eta_1 \le \eta_1$, and $\eta_0 \meet \delta_1 = \delta_0 \meet \eta_1$, we conclude that:
    \[
    \eta_0 \meet \delta_1 = \delta_0 \meet \eta_1 \le \eta_0 \meet \eta_1 = 0.
    \]
\end{itemize}

Furthermore, $\beta_0 \meet \delta_1$ and $\delta_0 \meet \beta_1$ also collapse to zero. Indeed, we have:
\[
\beta_0 \meet \delta_1 \le \beta_0 \meet \gamma_1 = \beta_0 \meet \gamma_0 = \eta_0 \le \delta_0
\]
and similarly:
\[
\delta_0 \meet \beta_1 \le \gamma_0 \meet \beta_1 = \gamma_1 \meet \beta_1 = \eta_1 \le \delta_1.
\]
Taking the join, we obtain $(\beta_0 \meet \delta_1) \join (\delta_0 \meet \beta_1) \le \eta_0 \join \eta_1 = \alpha_0 = \alpha_1 \le \gamma_0 = \gamma_1$. Since $\beta_0 \meet \delta_1 \le \delta_0 \meet \delta_1$ and $\delta_0 \meet \beta_1 \le \delta_0 \meet \delta_1$, taking the join gives $(\beta_0 \meet \delta_1) \join (\delta_0 \meet \beta_1) \le \delta_0 \meet \delta_1$. 

This yields:
\begin{align*}
    (\beta_0 \meet \delta_1) \join (\delta_0 \meet \beta_1) 
    &\le \delta_0 \meet \delta_1 \meet \alpha_0 = \eta_0 \meet \delta_1 \\
    &= \delta_0 \meet \delta_1 \meet \alpha_1 = \delta_0 \meet \eta_1,
\end{align*}
which implies $(\beta_0 \meet \delta_1) \join (\delta_0 \meet \beta_1) \le \eta_0$ and $(\beta_0 \meet \delta_1) \join (\delta_0 \meet \beta_1) \le \eta_1$. Taking the meet yields:
\[
(\beta_0 \meet \delta_1) \join (\delta_0 \meet \beta_1) \le 0.
\]
Finally, we show that $(\beta_0 \meet \beta_1) \join (\delta_0 \meet \delta_1) = \o_0$. From the hypothesis $\eta_0 \le (\beta_0 \meet \beta_1) \join (\delta_0 \meet \delta_1)$, it follows that:
\begin{align*}
\o_0 = \beta_0 \join \delta_0 &= (\eta_0 \join (\beta_0 \meet \beta_1)) \join (\eta_0 \join (\delta_0 \meet \delta_1)) \\
&= \eta_0 \join (\beta_0 \meet \beta_1) \join (\delta_0 \meet \delta_1) \\
&= (\beta_0 \meet \beta_1) \join (\delta_0 \meet \delta_1).
\end{align*}
The remaining meets and joins follow from Lemma 3.1 in \cite{ABF}.

It is not hard to see that in Figure \ref{Z5} none of the congruences appearing in it can collapse to another.
\end{proof}

\vspace{-0.2cm}

\begin{figure}[H]
\centering
\begin{tikzpicture}[scale=0.60, transform shape]
\draw (2,0)--(4,2);
\draw (4,2)--(4,4);
\draw (4,4)--(2,6);
\draw (2,6)--(0,4);
\draw (0,4)--(0,2);
\draw (0,2)--(2,0);
\draw (2,6)--(2,4);
\draw (2,4)--(0,2);
\draw (2,4)--(4,2);
\draw (0,2)--(2,4);
\draw (2,4)--(4,2);
\draw (2,4)--(4,2);
\draw (2,5)--(1,4);
\draw (1,4)--(0,2);
\draw (2,5)--(3,4);
\draw (3,4)--(4,2);
\draw (1,2)--(2,0);
\draw (3,2)--(2,0);
\draw (1,2)--(0,4);
\draw (1,2)--(4,4);
\draw (3,2)--(1,4);
\draw (3,2)--(3,4);

\draw[fill](2,0)circle[radius=0.05];
\draw[fill](4,2)circle[radius=0.05];
\draw[fill](4,4)circle[radius=0.05];
\draw[fill](2,6)circle[radius=0.05];
\draw[fill](0,4)circle[radius=0.05];
\draw[fill](0,2)circle[radius=0.05];
\draw[fill](2,4)circle[radius=0.05];
\draw[fill](2,5)circle[radius=0.05];
\draw[fill](1,4)circle[radius=0.05];
\draw[fill](3,4)circle[radius=0.05];
\draw[fill](1,2)circle[radius=0.05];
\draw[fill](3,2)circle[radius=0.05];

\node at (2,-0.3){$0$};
\node at (4.3,2){$\eta_1$};
\node at (4.3,4){$\beta_1$};
\node at (-0.3,2){$\eta_0$};
\node at (-0.3,4){$\beta_0$};
\node at (2.8,5){$\gamma_0 = \gamma_1$};
\node at (2,4.2){$\alpha_0 = \alpha_1$};
\node at (0.7,4){$\delta_0$};
\node at (3.3,4){$\delta_1$};
\node at (1,1.7){$\beta_0 \meet \beta_1$};
\node at (3,1.7){$\delta_0 \meet \delta_1$};
\node at (2,6.3){$\o_0=\o_1$};
\end{tikzpicture}
\caption{$\textbf{Z}_5$}
\label{Z5}
\end{figure}

We suspect that the condition $\eta_0 \le (\beta_0 \meet \beta_1) \join (\delta_0 \meet \delta_1)$ of Theorem \ref{thm5} cannot be expressed directly on the congruences of the original algebra $\alg A$.

We then apply \textit{Freese's Technique} to the lattice $\textbf{E}_2$ (Figure \ref{E2}) with respect to the atom $\alpha$. In this case, we observe that the resulting lattice is again uniquely determined.

\begin{Thm}
\label{thm6}
Let \textbf{A} be an algebra such that $\textbf{E}_2 \le \con(\mathbf{A})$ (Figure \ref{E2}). Then $\con(\mathbf{A}(\alpha))$ contains a sublattice isomorphic to $\textbf{Z}_6$ (Figure \ref{Z6}). The proof is omitted, as it is identical to that of $\textbf{Z}_{4}^1$
\end{Thm}

\vspace{-0.2cm}
\begin{figure}[H]
\centering
\begin{tikzpicture}[scale=0.70, transform shape]
\draw (2,0)--(4,2);
\draw (4,2)--(4,4);
\draw (4,4)--(2,6);
\draw (2,6)--(0,4);
\draw (0,4)--(0,2);
\draw (0,2)--(2,0);
\draw (2,6)--(2,4);
\draw (2,4)--(0,2);
\draw (2,4)--(4,2);
\draw (0,2)--(2,4);
\draw (2,4)--(4,2);
\draw (2,2)--(2,0);
\draw (0,4)--(2,2);
\draw (2,2)--(4,4);
\draw (2,6)--(1.5,5);
\draw (2,4)--(1.5,5);

\draw[fill](2,0)circle[radius=0.05];
\draw[fill](4,2)circle[radius=0.05];
\draw[fill](4,4)circle[radius=0.05];
\draw[fill](2,6)circle[radius=0.05];
\draw[fill](0,4)circle[radius=0.05];
\draw[fill](0,2)circle[radius=0.05];
\draw[fill](2,4)circle[radius=0.05];
\draw[fill](2,2)circle[radius=0.05];
\draw[fill](2,5)circle[radius=0.05];
\draw[fill](1.5,5)circle[radius=0.05];

\node at (2,-0.3){$0$};
\node at (4.3,2){$\eta_1$};
\node at (4.3,4){$\beta_1$};
\node at (-0.3,2){$\eta_0$};
\node at (-0.3,4){$\beta_0$};
\node at (2.8,5){$\gamma_0 = \gamma_1$};
\node at (0.9,5){$\delta_0 = \delta_1$};
\node at (2.8,4){$\alpha_0 = \alpha_1$};
\node at (2,6.3){$\o_0=\o_1$};
\node at (2.8,2){$\beta_0 \land \beta_1$};
\end{tikzpicture}
\caption{$\textbf{Z}_6$}
\label{Z6}
\end{figure}

The preceding theorems allow us to translate the results of Freese's technique into equivalent omission conditions for varieties. In particular, we obtain the following characterization.

\begin{Cor}\label{cor:omisN5}
The following equivalences are valid for a variety $\vv V$.
\begin{enumerate}
    \item $\vv V$ omits $\alg L_6$ if and only if it omits $\alg Z_1$;
    \item $\vv V$ omits $\alg L_7$ if and only if it omits $\alg Z_2$;
    \item $\vv V$ omits $\alg L_9$ if and only if it omits $\alg Z_3$;
    \item $\vv V$ omits $\alg L_{15}$ if and only if it omits $\alg Z^1_4$;
     \item $\vv V$ omits $\alg E_{2}$ if and only if it omits $\alg Z_6$.
\end{enumerate}
\end{Cor}

The proof of the previous corollary follows directly from theorems \ref{thm1}, \ref{thm2}, \ref{thm3}, \ref{thm4}, \ref{thm6} respectively. Note also that explicit examples of lattices witnessing the constructions of the theorems of the section can be produced using a similar strategy to the one used in Example 3.7 in \cite{ABF} or Example 4.9 of \cite{Fioravanti2026}.

\section{Conclusions}
\label{sec:conc}

In this paper, we have applied Freese's technique to several known lattices generating coverings of the smallest non-modular variety. Several questions remain open. First, it would be useful to determine when Freese's technique identifies a unique lattice whose omission is equivalent to that of the original lattice, as opposed to allowing multiple possibilities \cite{ABF}.

Another question concerns the omission filter of finite subdirectly irreducible lattices. To our knowledge, only four non-trivial Mal'cev classes are known to coincide with the omission class of such a lattice: Taylor varieties, varieties whose congruence variety is a proper subvariety of the lattice variety, congruence modular varieties, and congruence meet-semidistributive varieties. Are these the only such classes? More generally, can we establish necessary or sufficient conditions for a finite subdirectly irreducible lattice to have an omission class that is a Mal'cev class?

Further applications of Freese's technique to lattices associated with significant Mal'cev conditions may yield new characterizations or reveal previously unknown ones. More broadly, it remains to determine which congruence varieties admit natural characterizations by lattice omission, thereby clarifying the differences between congruence varieties and varieties of lattices. 

Finally, combining Freese's technique with commutator theory offers a promising direction: restricting attention to omitted lattices whose congruences satisfy suitable commutator properties may simplify the resulting constructions and lead to stronger characterizations. See \cite{ABF, Fioravanti2024com} for related developments.

\section*{Acknowledgements}

The research of the first author was supported by Charles University Prague under grant number PRIMUS/24/SCI/008.

\end{document}